\documentclass[a4paper]{article}

\usepackage[english]{babel}
\usepackage[utf8x]{inputenc}
\usepackage[T1]{fontenc}
\usepackage{latexsym,amssymb,amsmath,amsfonts,amscd} 
\usepackage[square,sort,comma,numbers]{natbib}
\usepackage{amsmath}
\usepackage{graphicx}
\usepackage[colorinlistoftodos]{todonotes}
\usepackage[colorlinks=true, allcolors=blue]{hyperref}
\usepackage{color}

\newtheorem{theorem}{Theorem}
\newtheorem{lemma}[theorem]{Lemma}
\newtheorem{definition}[theorem]{Definition}
\newtheorem{corollary}[theorem]{Corollary}
\newtheorem{proposition}[theorem]{Proposition}
\newtheorem{example}[theorem]{Example}
\newtheorem{remark}[theorem]{Remark}

\newtheorem{conjectura}{Conjecture}
\newenvironment{proof}[1][Proof]{\noindent\textbf{#1\,} }{\hfill \rule{0.5em}{0.5em}\medskip}

\title{$\mathbb{Z}_2$-structures on the Grassmann algebra and the isomorphism problem}
\author{
	Alan Guimar\~aes\\
	Departamento de Matemática\\
	Universidade Federal do Rio Grande do Norte, Natal, RN, Brazil\\
	alan.guimaraes@ufrn.br\\	
    \\
    Ana Beatriz Gomes da Silva\\
	Unidade Acadêmica de Matemática\\
	Universidade Federal de Campina Grande, Campina Grande, PB, Brazil\\
	anabeatriz0504@outlook.com\\
	\\
	Diogo Diniz\thanks{ {\bf Corresponding Author}}\\
	Unidade Acadêmica de Matemática\\
	Universidade Federal de Campina Grande, Campina Grande, PB, Brazil\\
	diogodpss@gmail.com\\
	\\
	Lígia Danielly Rocha dos Santos\\
	Departamento de Matemática\\
	Universidade Federal do Rio Grande do Norte, Natal, RN, Brazil\\
	ligiadanielly68@gmail.com\\
    \\
	}

    \date{}

\begin{document}
\maketitle
\begin{abstract}

Let $E$ be the Grassmann algebra of an infinite dimensional vector space $L$ over a field of characteristic different from $2$. We prove that, under mild conditions, $\mathbb{Z}_2$-structures on $E$ (superalgebra or algebra with involution) are isomorphic to homogeneous ones. We show that, in general, homogeneous structures on $E$ are not determined, up to isomorphism, by its graded identities. For superalgebras this holds if and only if the dimension of $L$ is countable.


\medskip

\end{abstract}

\section{Introduction}

Let $L$ be a vector space over a field $F$ of characteristic different from two. The Grassmann algebra (or exterior algebra) of $L$, denoted by $\Lambda(L)$, is defined as the quotient of the tensor algebra
\[
T(L) \;=\; F \oplus L \oplus (L \otimes L) \oplus (L \otimes L \otimes L) \oplus \cdots
\]
by the two-sided ideal $I$ generated by all tensors of the form $v \otimes v$ with $v \in L$. Equivalently,
\[
\Lambda(L) \;=\; T(L) / I.
\]
The multiplication in $\Lambda(L)$ is induced by the tensor product and is denoted by juxtaposition (called the \emph{wedge product}). By construction, one has $v w = - w v$ for all  $v,w \in L$. The Grassmann algebra $\Lambda(L)$ is naturally graded,
\[
\Lambda(L) \;=\; \bigoplus_{k=0}^{\infty} \Lambda^k(L),
\]
where $\Lambda^0(L) = F$, $\Lambda^1(L)=L$, and $\Lambda^k(L)$ is spanned by wedge products $v_1 v_2 \cdots v_k$ with $v_i \in L$. If $\dim(L) = n < \infty$ and $\{\xi_{1},\dots,\xi_{n}\}$ is a basis of $L$, then a basis of $\Lambda(L)$ is given by
\[
\left\{\, \xi_{i_1} \xi_{i_2} \cdots \xi_{i_t} \;\middle|\; 
0 \leq t \leq n, \; 1 \leq i_1 < i_2 < \cdots < i_t \leq n \,\right\},
\]
and therefore $\dim \Lambda(L) = 2^n$. Henceforth we denote $\Lambda(L)$ simply by $E$ and, unless stated otherwise, we assume that $L$ is countably infinite-dimensional with basis $\{ \xi_{1}, \xi_{2}, \xi_{3}, \ldots \}$.
The algebra $E$ is the vector space with a basis consisting of 1 and all products $\xi_{i_1}\xi_{i_2}\cdots \xi_{i_k}$, where $i_{1}<i_{2}<\ldots <i_{k}$, $k\geq 1$. The length of $\xi_{i_1}\xi_{i_2}\cdots \xi_{i_k}$ is the number $k$ that is denoted by $|\xi_{i_1}\xi_{i_2}\cdots \xi_{i_k}|$. We shall denote the above canonical basis of $E$ by $B_{E}$. Let $E_{(0)}$ be the vector space spanned by 1 and all products $\xi_{i_1}\cdots \xi_{i_k}$ with even $k$ while $E_{(1)}$ is the vector space spanned by the products with odd $k$. It is well known that $E=E_{(0)}\oplus E_{(1)}$ is the natural $\mathbb{Z}_2$-grading and $E_{(0)}=Z(E)$ (here $Z(E)$ denotes the center of $E$). The study of the Grassmann algebra, with its natural $\mathbb{Z}_2$-grading, is a key aspect of the theory of algebras with polynomial identities. In \cite{basekemer2, kemer pi}, Kemer developed a comprehensive theory of varieties of associative algebras with polynomial identities, where the natural $\mathbb{Z}_2$-grading on $E$ and graded polynomial identities were of central importance.

The classification of group gradings on a given algebra is an important problem, for matrix algebras over algebraically closed fields this was done in \cite{BZ}. For matrix algebras of prime order over arbitrary fields, with mild conditions, the classification of group gradings up to isomorphism was obtained in \cite{DG}. For the Grassmann algebra the problem is quite difficult, and even classifying the gradings by $\mathbb{Z}_2$ is still an open problem. More precisely, $\mathbb{Z}_2$-gradings in which the generators are homogeneous can be obtained simply by assigning a degree to each generator, these are the so-called homogeneous gradings. It is an open problem if every $\mathbb{Z}_2$-grading on a Grassmann algebra is isomorphic to a homogeneous one. A closely related problem is the classifications of the involutions on $E$ and the description of the corresponding $\ast$-identities. We remark that both problems can be stated in the language of $\mathbb{Z}_2$-actions on $E$: the actions by automorphisms correspond to the $\mathbb{Z}_2$-gradings; and the actions by anti-automorphisms correspond to the involutions. The $\mathbb{Z}_2$-graded identities and the identities with involution coincide wit the $\mathbb{Z}_2$-identities in each case, see \cite[Chapter 3]{GZ}.

An important and, in general, hard problem in PI-theory is the so-called isomorphism problem. It concerns determining when two algebras that satisfy the same set of polynomial identities are actually isomorphic as algebraic structures. While PI-equivalence captures an important aspect of their behavior—namely, having identical $T$-ideals—it does not necessarily imply that the algebras share the same structure. The isomorphism problem thus asks: given two PI-algebras with the same polynomial identities, under what additional conditions can one guarantee that they are isomorphic? This question becomes particularly intricate in the presence of gradings, involutions, or other algebraic structures.  We recall that if $G$ is a finite group and $A$ and $B$ are finite dimensional simple 
$G$-graded algebras over an algebraically closed field then $A$ and $B$ are isomorphic as 
graded algebras if and only if they satisfy the same graded polynomial identities. This 
fact has been established by several authors (and also in the Lie and Jordan setting and for non-associative algebras in general, see \cite{BD}); recently Bahturin and Yasumura obtained a very general result in that direction. We direct the reader to the papers \cite{Bahtya 1, Bahtya 2} for more details and further references. For the analogous problem for real graded division algebras we refer the reader to \cite{BD}. In \cite{DDSS} it is shown that any two-dimensional Jordan algebras over a finite field are isomorphic if and only if they satisfy the same polynomial identities. The situation is reversed when $F$ is infinite, even if it is algebraically closed. In the paper \cite{ABC}, the authors construct a class of $\mathbb{Z}$-gradings (the so-called $\mathbb{Z}$-gradings of full support) on the Grassmann algebra that are PI-equivalent but not isomorphic as $\mathbb{Z}$-graded algebras.

Let $\mathrm{Aut}^{\ast}(E)$ be the group of automorphisms and anti-automorphisms of $E$, and let $\varphi\in \mathrm{Aut}^{\ast}(E)$ be of order at most two (i.e., $\varphi^{2}=\mathrm{Id}$). Here, an anti-automorphism of order two is referred to as an \textit{involution}. For each $x\in E$, we write $x^{\varphi} = \varphi(x)$. For a thorough study of algebras with involution, we refer to \cite{the book of involutions}. From any automorphism (or involution) $\varphi\in \mathrm{Aut}^{\ast}(E)$, one can obtain a corresponding automorphism (or involution, respectively) $\varphi_{l}\in \mathrm{Aut}^{\ast}(E)$ that satisfies $\varphi_{l}(L)=L$. We refer to $\varphi_{l}$ as the \textit{linearization} of $\varphi$. The structure of $E$ is then analyzed based on the nature of $\varphi$. If $\varphi$ is an automorphism, the corresponding $\mathbb{Z}_2$-grading (superalgebra) on $E$ is denoted by $E_{\varphi}$. If $\varphi$ is an anti-automorphism, the pair $(E,\varphi)$ is referred to as an algebra with involution. Given automorphisms (or involutions) $\varphi$ and $\psi$, if there exists an automorphism $f:E\to E$ such that $f(x^{\varphi})=f(x)^{\psi}$, then the superalgebras (or algebras with involution) $E_{\varphi}$ and $E_{\psi}$ ($(E, \varphi)$ and $(E, \psi)$, respectively) are said to be $\mathbb{Z}_2$-isomorphic ($\ast$-isomorphic, respectively). 

When $\varphi(L)=L$ and $\varphi$ is an automorphism, the papers \cite{disil, centroneP, LFG} describe the $T_2$-ideal $T_{2}(E_{\varphi})$ of $\mathbb{Z}_2$-graded polynomial identities. For any involution $\varphi$, the authors of \cite{centdimasdalton} describe the $\ast$-ideal $T_{\ast}(E,\varphi)$ and proved that $T_{\ast}(E,\varphi)=T_{\ast}(E,\varphi_{l})$. The initial studies in this direction were conducted by Anisimov in 2001–2002 (see \cite{anisimov 1, anisimov 2}). To date, there is no classification of the structures of $\mathbb{Z}_2$-gradings and algebras with involution on the Grassmann algebra, which motivated the production of this paper. 

The main results of this paper are as follows. In Section \ref{the map f}, we provide conditions under which the automorphism (or involution) $\varphi$ leads to isomorphism between $E_{\varphi}$ and $E_{\varphi_{l}}$ ($(E,\varphi)$ and $(E,\varphi_{l})$, respectively). As a consequence, we show that the structure $E_{\varphi}$ is fully determined by its $\mathbb{Z}_2$-graded polynomial identities. This provides a partial answer to the conjecture posed in \cite{anagomes}. We hope the results in this section offers insight into obtaining a general classification of the $\mathbb{Z}_2$-gradings of the Grassmann algebra. In section \ref{section homogeneous case}, we explore the homogeneous case, where  $\varphi(L) = L$. We establish a necessary and sufficient condition for two homogeneous involutions to result in isomorphic algebras with involution. As a corollary, we conclude that, in general, an algebra with involution cannot be determined solely by its $\ast$-polynomial identities. However, we show that the homogeneous $\mathbb{Z}_2$-gradings on $E$ are classified up to isomorphism by their graded polynomial identities if and only if the dimension of $L$ is countable (finite or infinite). Finally, in Section \ref{section examples}, we present concrete examples of non-homogeneous involutions of $E$, and as an application of the results from Section \ref{the map f}, we classify the corresponding algebras with involution.

\section{Preliminaries}\label{Preliminaries}

In this section, we present the basic and necessary concepts for understanding the results of the next sections.

\subsection{Basic concepts}
Let $A$ be an algebra over a field $F$ of characteristic different from $2$. The set $\mathrm{Aut}^{\ast}(A)$ of automorphisms and anti-automorphisms of $A$ is a group under the composition of functions, and the subgroup $\mathrm{Aut}(A)$ of automorphisms of $A$ has index at most $2$ (see \cite{GZ}). Let $\varphi$ be an element of order at most two of $\mathrm{Aut}^{\ast}(A)$. Since $\varphi^2=\mathrm{Id}$ the map $\varphi$ is diagonalizable and we have a decomposition 
\begin{align}\label{decomp}
A=A^{(\varphi, +)}\oplus A^{(\varphi, -)},
\end{align}
where $A^{(\varphi, +)}=\{a\in A\mid \varphi(a)=a\}$ and $A^{(\varphi, -)}=\{b\in A\mid \varphi(b)=-b\}$. Then if $\varphi$ is an automorphism the decomposition (\ref{decomp}) is a $\mathbb{Z}_2$-grading on $A$ where $A^{(\varphi, +)}$ is the neutral component and $A^{(\varphi, -)}$ is the homogeneous component of the elements of degree $1$. We denote this grading $A_{\varphi}$. When $\varphi$ is an anti-automorphism, and thus an involution, $A^{(\varphi, +)}$ is the subspace of symmetric elements of $A$ and $A^{(\varphi, -)}$ is the subspace of skew-symmetric elements of $A$. In this case, we say that $(A,\varphi)$ is an involution algebra.

 We define next $\mathbb{Z}_2$-identities for an algebra $A$. Two different cases are treated simultaneously: one in which $\mathbb{Z}_2$ acts by automorphisms and one in which $\mathbb{Z}_2$ acts by anti-automorphisms. Let $Y=\{y_1,y_2,\dots\}$ and $Z=\{z_1,z_2,\dots\}$ be disjoint infinite countable sets and let $F\langle Y\cup Z \rangle$ be the free algebra freely generated by $Y\cup Z$. Now construct an action of $\mathbb{Z}_2=\langle \tau \rangle$ on $F\langle Y\cup Z \rangle$ in the following way: let $\tau(y_i)=y_i$ and $\tau(z_i)=-z_i$ for all $i\in \mathbb{N}$ and extend this to an action of $\mathbb{Z}_2$ in $F\langle Y\cup Z \rangle$ in two different ways: one in which $\tau$ is an automorphism and one in which $\tau$ is an anti-automorphism. In both cases $F\langle Y\cup Z \rangle$ is the free algebra with $\mathbb{Z}_2$-action and one can define a $\mathbb{Z}_2$-identity for an algebra $A$ with $\mathbb{Z}_2\subset \mathrm{Aut}^{\ast}(A)$ in the usual way: a polynomial that lies in the kernel of the homomorphisms from $F\langle Y\cup Z \rangle$ to $A$ that commute with the $\mathbb{Z}_2$-action.

Assume that $\tau$ is an automorphism, then the corresponding decomposition in (\ref{decomp}) is a $\mathbb{Z}_2$-grading and $F\langle Y\cup Z \rangle$ is the free $\mathbb{Z}_2$-graded algebra where the indeterminates in $Y$ have degree $0$ and the indeterminates in $Z$ have degree $1$. Then $f(y_1,\dots, y_m, z_1,\dots, z_n)\in F\langle Y\cup Z \rangle$ is a $\mathbb{Z}_2$-graded identity for $A_{\varphi}$ if 
\begin{align}\label{defid}
f(a_1,\dots, a_m,b_1,\dots, b_n)=0,
\end{align}
whenever $a_1,\dots, a_m\in A^{(\varphi, +)}$ and $b_1,\dots, b_n\in A^{(\varphi, -)}$. This coincides with the notion of $\mathbb{Z}_2$-identity for an algebra $A$ when the action on $A$ is by automorphisms, see \cite[Proposition 3.3.6]{GZ}. We denote by $T_{2}(A_{\varphi})$ the set of all $\mathbb{Z}_2$-graded identities for $A_{\varphi}$. This set is an ideal of $F\langle Y\cup Z \rangle$ that is invariant under all $\mathbb{Z}_2$-graded endomorphisms of $F\langle Y\cup Z \rangle$.

Now assume that $\tau$ is an anti-automorphism, then it is an involution and $F\langle Y\cup Z \rangle$ is the free algebra with involution. The notion of $\mathbb{Z}_2$-identities in this case coincides with the notion of identity with involution. To keep the notation consistent with most papers in the subject we use the notation $\ast$ instead of $\tau$. Then $f(y_1,\dots, y_m, z_1,\dots, z_n)\in F\langle Y\cup Z \rangle$ is an $\ast$-identity for $(A,\varphi)$ if (\ref{defid}) holds, here $\varphi$ is an involution on $A$. We define $T_{\ast}(A,\varphi)$ as the set of all $\ast$-identities of $(A,\varphi)$. The set $T_{\ast}(A,\varphi)$ is an $\ast$-ideal and it is invariant under all $\ast$-endomorphisms of the polynomial algebra.



\subsection{Elements in $Aut^{\ast}(E)$ of order 2}\label{simplification}

We recall that $E$ is the Grassmann algebra of the vector space $L$ with basis $\{\xi_{1}, \xi_{2}, \dots\}$. Let $\varphi \in \mathrm{Aut}^{\ast}(E)$ be an element of order at most two, that is, $\varphi^{2} = \mathrm{Id}$. The results in this section were originally presented in \cite{centdimasdalton}, where the authors restricted their attention to the case of involutions.

For all $j$, we assume that
\[\varphi(\xi_{j}) = \sum_{i=1}^{\infty}\alpha_{ij}\xi_{i} + c_{j},\]
where $c_{j}$ is a linear combination of monomials of length at least two, and the sum is finite.

Define the linear transformation $\varphi_{l}: L\to L$ by 
\[\varphi_{l}(\xi_{j}) = \sum_{i=1}^{\infty}\alpha_{ij}\xi_{i}.\]
 We extend this to an endomorphism of $E$, still denoted $\varphi_{l}$, which is called the \textit{linearization} of $\varphi$.




\begin{lemma}\label{composition}
   If $\theta,\psi$ be automorphisms of $E$ then $(\theta \circ \psi)_l = \theta_l \circ \psi_l$. In particular, $\theta_l$ is an automorphism of $E$.
\end{lemma}

\begin{proof}

Denote by $I$ the subspace of $E$ generated by the monomials $\xi_{i_1}\cdots \xi_{i_k}$ with $k\geq 2$. It is clear that $I$ is an ideal of $E$ invariant under all automorphisms of $E$. Indeed $I=J(E)^2$, where $J(E)$ is the Jacobson radical of $E$.
    Let us write $\theta(\xi_i) = \sum_{j}\alpha_{ji}\xi_j + c_i$ and $\psi(\xi_i) = \sum_{k} \gamma_{ki}\xi_k + d_i$, where $c_i,d_i\in I$ for all $i$. Hence, $\theta_l(\xi_i) = \sum_{j}\alpha_{ji}\xi_j$, 
 and $\psi_l(\xi_i) = \sum_{k} \gamma_{ki}\xi_k$. 

    We have \begin{align*}
        (\theta \circ \psi)(\xi_i) &= \theta\left(\sum_{k} \gamma_{ki}\xi_k + d_i\right) \\
        &= \sum_{k} \gamma_{ki}\theta(\xi_k) + \theta(d_i) \\
        &\equiv_I\sum_{k} \gamma_{ki} \left(\sum_{j}\alpha_{jk}\xi_j\right) = \sum_{k,j}\gamma_{ki}\alpha_{jk}\xi_j.
    \end{align*}
Hence we conclude that  $$(\theta \circ \psi)_l(\xi_i) = \sum_{k,j}\gamma_{ki}\alpha_{jk}\xi_j=(\theta_l \circ \psi_l)(\xi_i).$$ Since this holds for every $\xi_i$ it follows that $(\theta \circ \psi)_l = \theta_l \circ \psi_l$.
This equality implies that \[\theta_l\circ(\theta^{-1})_l=(\theta^{-1})_l\circ \theta_l=Id,\] hence $\theta_l$ is an automorphism of $E$.

\end{proof}

An immediate consequence of this lemma is the following corollary.

\begin{corollary}\label{linearization is isom}
	The linearization $\varphi_{l}$ of $\varphi$ satisfies $\varphi_{l}^{2} = \textrm{Id}$. 
\end{corollary}
    
    





When $\varphi$ is an anti-automorphism, the extension of $\varphi_l:L\rightarrow L$ to an anti-automorphism of $E$ is defined as
\[\varphi_{l}(1) = 1 \textrm { and }\varphi_{l}(\xi_{i_{1}}\cdots \xi_{i_{k}})=\varphi_{l}(\xi_{i_{k}})\cdots \varphi_{l}(\xi_{i_{1}}), \]
for all $k$, with $i_{1}<\cdots < i_{k}$. To prove that $\varphi_l$ is bijective we need an analogous version of Lemma \ref{composition} for anti-automorphisms. Then if $\varphi$ is an involution we conclude that $\varphi_l^2=Id$, therefore $\varphi_l$ is also an involution. This discussion and Corollary \ref{linearization is isom} prove the following result.


\begin{proposition}
	If $\varphi$ is an automorphism (or anti-automorphism) of order 2, the linear transformation $\varphi_{l}: E\to E$ is an automorphism (anti-automorphism, respectively) of order at most two.
\end{proposition}

Since $\mathrm{char}\,F\neq 2$ any linear automorphism of $L$ of order at most $2$ is diagonalizable. This allows us to obtain a basis for $L$, and thus a set of generators of $E$, that is more convenient for our purposes. This is done in the next lemma.

\begin{lemma}\label{base Omega}
		Let $\varphi$ be an element of $Aut^{\ast}(E)$ of order at most two. There exists a basis $\Omega=\{e_{1}, e_{2}, \ldots\}$ of $L$ such that  $\varphi_{l}(e_{i})=\pm e_{i}$, for all $i$.
	\end{lemma}
	
\begin{proof}
	For each $i$, we have that 
	\[\xi_{i} = \dfrac{\varphi_{l}(\xi_{i}) + \xi_{i}}{2} + \dfrac{(-\varphi_{l}(\xi_{i}) + \xi_{i})}{2}.\]
	
	Let $a_{i}=\dfrac{\varphi_{l}(\xi_{i}) + \xi_{i}}{2}$ and  $b_{i}=\dfrac{-\varphi_{l}(\xi_{i}) + \xi_{i}}{2}$, and note that $a_{i}, b_{i}\in L$, for all $i$. The set $S=\{a_{i}, b_{i}\mid i\in\mathbb{N}\}$ generates $L$ and $\varphi_{l}(v)=\pm v$, for all $v\in S$. So there exists basis $\Omega = \{e_{1}, e_{2}, \ldots\}$ of $L$ contained in $S$, and the result follows.
\end{proof}

\begin{remark}\label{four remarks}
	Let $\varphi\in Aut^{\ast}(E)$ of order at most two. From now on, we fix the basis $\Omega$ of Lemma \ref{base Omega}. Notice that
	\begin{enumerate}
		\item [(a)] The unitary subalgebra of $E$ generated by $\Omega$ is exactly $E$ and $e_{i}e_{j} = -e_{j}e_{i}$, for all $i, j$.
		
		\item [(b)] The set $D=\{1\}\cup \{e_{i_1}\cdots e_{i_k}\mid 1\leq i_{1}<\cdots< i_{k}, k\in\mathbb{N}\}$ forms a basis of $E$.
		\item [(c)] If $v\in D$, $v\neq 1$, then $\varphi(v)= \varphi_{l}(v) + v^{\prime} = \pm v + v^{\prime}$,
		where $v^{\prime}$ is a linear combination of elements of $D$ of length greater than the length of $v$.
   
   \item [(d)] The subalgebra of $E$ generated by $\Omega$ is the non-unitary Grassmann algebra and is denoted by $E^\prime$.

  \item [(e)] Let $t\in\mathbb{N}$. We define $E_{t}$ as the subspace of $E$ spanned by all monomials in $D$ of length $t$. 
  \end{enumerate}
\end{remark}


\begin{definition}
    Let $\varphi\in Aut^{\ast}(E)$ of order at most two such that $\varphi(v)\in L$, for all $v\in L$.
    \begin{enumerate}
        \item [(a)] When $\varphi$ is an involution, we say that $\varphi$ is a homogeneous involution.
        \item [(b)] When $\varphi$ is an automorphism, we say that $E_{\varphi}$ is a homogeneous superalgebra.
    \end{enumerate}
\end{definition}

When $\varphi(v)\in L$, for all $v\in L$, we can write
\[L=L^{\varphi, +}\oplus L^{\varphi, -},\]
where $L^{\varphi, +}=\{v\in L\mid \varphi(v)=v\}$ and $L^{\varphi, -}=\{v\in L\mid \varphi(v)=-v\}$ are subspaces of $L$.
In this case, we define
\[c_{+}(\varphi)= \dim L^{\varphi, +} \textrm{ and } c_{-}(\varphi)= \dim L^{\varphi, -}.\]

\section{$\mathbb{Z}_2$-gradings and the isomorphism problem}\label{the map f}

\subsection{The canonical map}


In \cite{anagomes}, the authors proposed the following conjecture:

\begin{conjectura}\label{conj 1}
Every $\mathbb{Z}_2$-grading of $E$ is $\mathbb{Z}_2$-graded isomorphic to some homogeneous $\mathbb{Z}_2$-grading of $E$.
\end{conjectura}

The following result shows that, given an automorphism $\varphi$ of order two of $E$, the only homogeneous superalgebra that can be isomorphic to $E_{\varphi}$ is $E_{\varphi_l}$.

\begin{theorem}
Let $\varphi$ be an automorphism (or involution) of order at most two of $E$. Then $E_{\varphi}$ is isomorphic to a homogeneous grading of $E$ (resp., $\varphi$ is a homogeneous involution) if and only if $E_{\varphi}\simeq E_{\varphi_l}$ (resp., ($E,\varphi) \simeq (E,\varphi_l$)).
\end{theorem}
\begin{proof}
First, observe that any homogeneous grading on $E$ can be realized as $E_{\psi}$, 
where for all $i$ there exists $\alpha_i\in F$ such that $\psi(e_{i}) = \alpha_{i} e_{i}$ .
Assume now that $E_{\varphi} \simeq E_{\psi}$. 
In this case, we have $\psi = \psi_l$, so $E_{\varphi} \simeq E_{\psi_l}$. 
Therefore, there exists a $\mathbb{Z}_2$-graded isomorphism 
\[ K \colon E_{\varphi} \longrightarrow E_{\psi_l}, \]
i.e., $\psi_l \circ K = K \circ \varphi$.  
From Lemma~\ref{composition}, it follows that  
\[
\psi_l \circ K_l 
= (\psi_l \circ K)_l 
= (K \circ \varphi)_l 
= K_l \circ \varphi_l.
\]
Since $K_l$ is an isomorphism, we conclude that 
$E_{\varphi_l} \simeq E_{\psi_l}$, and hence 
$E_{\varphi} \simeq E_{\psi_l} \simeq E_{\varphi_l}$.  
The converse is immediate, since $E_{\varphi_l}$ is a homogeneous grading.
\end{proof}


Let $\varphi$ be an element of $\mathrm{Aut}^{\ast}(E)$ such that $\varphi^2=\mathrm{Id}$. The primary goal of this section is to establish conditions on $\varphi$ under which the algebras induced by $\varphi$ and $\varphi_l$ are isomorphic.

Due to Item (c) of Remark \ref{four remarks}, we assume that 
\[\varphi(e_n)=\alpha_ne_n+v_n\]
where $\alpha_n=\pm 1$ and $v_n$ is a linear combination of monomials in $D$ of length $\geq 2$. Let $\varphi_l: E\rightarrow E$ be the map such that $\varphi_l(e_n)=\alpha_ne_n$ for all $n$ and $\varphi_l$ is an automorphism if $\varphi$ is an automorphism and $\varphi_l$ is an involution if $\varphi$ is an involution. We use the notation $x^{\varphi}$ instead of $\varphi(x)$.

Let $f:E\rightarrow E$ be the linear map such that \[f(e_{i_1}\cdots e_{i_n})=(2\alpha_{i_1}e_{i_1}+v_{i_1})\cdots (2\alpha_{i_n}e_{i_n}+v_{i_n}),\] for all $e_{i_1}\cdots e_{i_n}\in D$.

\begin{definition}
    The map $f$ above is called the canonical map for $E_{\varphi}$.
\end{definition}

Under certain conditions, the linear map $f$ exhibits favorable properties, as shown below.

\begin{theorem}\label{good}
Let $f$ be the linear map defined above. Then
\begin{enumerate}
\item[(i)] $f$ is an injective map;
\item[(ii)] $f$ is surjective if and only if $v_i\in \mathrm{Im}\, f$ for all $i$;
\item[(iii)] $f$ is a homomorphism if and only if $v_iv_j=-v_jv_i$ for all $i,j$;
\item[(iv)] If $f$ is a homomorphism then $f(x^{\varphi_l})=f(x)^{\varphi}$ for all $x\in E$.
\end{enumerate} 
\end{theorem}
\begin{proof}
First, we prove $(i)$.
To show this, let $u\in\ker(f)$. Assuming $u\neq 0$, we can write $u=\lambda_{1}u_{1}+\cdots + \lambda_{t}u_{t}$, where $\lambda_{1},\ldots, \lambda_{t}$ are non-zero scalars, $u_{1}, \ldots, u_{t}$ are distinct elements of $D$, $1\leq|u_{1}|\leq \cdots\leq |u_{t}|$ and $u_{1}=e_{i_1}\ldots e_{i_m}$. 

So

\[0=f(u)= \lambda_{1}2^{m}\alpha_{i_1}\ldots\alpha_{i_m}  u_{1}+R,\]
where $R$ is a linear combination of elements of $D$ different from $u_1$. It follows that $\lambda_{1}=0$, which is a contradiction. Therefore, $f$ is injective.

The proof of $(ii)$ is clear from the definition of $f$. 

We prove next that $(iii)$ holds. Note that $f$ is a homomorphism if and only if $f(e_i)f(e_j)=-f(e_j)f(e_i)$ for all $i,j$. Given $k,l\in\mathbb{N}$ define $w_{k,l}=\alpha_ke_kv_l+\alpha_lv_ke_l$. Note that $\varphi\in \mathrm{Aut}^{\ast}(E)$, therefore for all $i,j$ we have $\varphi(e_i)\varphi(e_j)=-\varphi(e_j)\varphi(e_i)$. Then 
\begin{align*}
(\alpha_ie_i+v_i)(\alpha_je_j+v_j)=-(\alpha_je_j+v_j)(\alpha_ie_i+v_i).
\end{align*}
 The equality above implies that 
\begin{align}\label{eqsimpminus}
w_{i,j}+v_iv_j=-w_{j,i}-v_jv_i.
\end{align}
Moreover $f(e_i)f(e_j)=-f(e_j)f(e_i)$ if and only if
\begin{align}\label{equivf}
2w_{i,j}+v_iv_j=-2w_{j,i}-v_jv_i.
\end{align}
Now assume that $v_iv_j=-v_jv_i$ for all $i,j$. Then (\ref{eqsimpminus}) implies that
$w_{i,j}=-w_{j,i}$ for all $i,j$. Therefore (\ref{equivf}) holds and $f$ is a homomorphism. Now we assume that $f$ is a homomorphism.  Then (\ref{eqsimpminus}) and (\ref{equivf}) hold. These two equalities imply that $v_iv_j=-v_jv_i$.

Now we prove $(iv)$. We have \[f(e_i^{\varphi_l})=f(\alpha_i e_i)=\alpha_i(2\alpha_ie_i+v_i)=2e_i+\alpha_iv_i.\]
Moreover since $\varphi^2=\mathrm{Id}$ we conclude that $\varphi(v_i)=-\alpha_iv_i$, therefore \[f(e_i)^{\varphi}=(2\alpha_ie_i+v_i)^{\varphi}=2\alpha_i(\alpha_ie_i+v_i)-\alpha_iv_i=2e_i+\alpha_iv_i.\] Hence we conclude that $f(e_i^{\varphi_l})=f(e_i)^{\varphi}$ for all $i$. Since $\varphi$ and $\varphi_l$ are both automorphisms or anti-automorphisms and $f$ is a homomorphism this implies that $(iv)$ holds.
\end{proof}

\subsection{Homogeneous $\mathbb{Z}_2$-gradings and the canonical map}
As an application of Theorem \ref{good}, we will show that the Conjecture \ref{conj 1} holds in several cases.

If the map $f:E\rightarrow E$ is a surjective endomorphism of $E$ then it follows from $(i)$ and $(iv)$ in Theorem \ref{good} that $f$ is an isomorphism from $E_{\varphi_l}$ to $E_{\varphi}$ if $\varphi$ is an automorphism. Moreover if $\varphi$ is an involution then $f$ is a $\ast$-isomorphism from $(E,\varphi_l)$ to $(E,\varphi)$.

We seek for sufficient conditions to ensure that $f$ is an automorphism of $E$. The remark above implies that in this case it is an isomorphism from a homogeneous structure ($\mathbb{Z}_2$-grading or involution) to a not necessarily homogeneous one.

\begin{corollary}\label{vi in Er}
If there exists $r>1$ such that $v_i\in E_r$ for all $i$ then $f$ is an automorphism of $E$.
\end{corollary}
\begin{proof}
Note that in (\ref{eqsimpminus}) the elements $w_{i,j}$ and $w_{j,i}$ lie in $E_{r+1}$ while $v_iv_j$ and $v_jv_i$ lie in $E_{2r}$. Since $r>1$ we conclude that $v_iv_j=-v_jv_i$. Hence Theorem \ref{good} implies that $f$ is an injective homomorphism. 

Now we prove that $f$ is surjective. We have \[e_n=(e_n^{\varphi})^{\varphi}=(\alpha_n e_n+v_n)^{\varphi}=\alpha_n(\alpha_ne_n+v_n)+v_n^{\varphi},\] therefore we conclude that $v_n^{\varphi}=-\alpha_n v_n$. We consider the case where $\varphi$ is an involution, the proof when $\varphi$ is an automorphism is analogous. Let $v_n=\sum_i\lambda_ie_{i_1}\cdots e_{i_r}$,  then
\begin{equation}\label{v_neigenvectori3}
    -\alpha_n \left(\sum_i\lambda_ie_{i_1}\cdots e_{i_r}\right)=\sum_i\lambda_i(\alpha_{i_r}e_{i_r}+v_{i_r})\cdots(\alpha_{i_1}e_{i_1}+v_{i_1}).
\end{equation}
For each $i$ such that $\lambda_i\neq 0$ we write
\begin{equation*}
    (\alpha_{i_r}e_{i_r}+v_{i_r})\cdots(\alpha_{i_1}e_{i_1}+v_{i_1})=u_{i,0}+\cdots + u_{i,r},
\end{equation*}
where $u_{i,k}$ denotes the sum of the parcels in the expansion of the left-hand side that are the product of $k$ elements in the set $S_i=\{\alpha_{i_l}e_{i_l}\mid l=1,\dots, r\}$ and $r-k$ elements of the set $T_i=\{v_{i_l}\mid l=1,\dots, r\}$. Now let $u_k=\sum_i\lambda_iu_{i,k}$. It follows from (\ref{v_neigenvectori3}) that 
\begin{equation}\label{v_neigenvectori4}
    -\alpha_n \left(\sum_i\lambda_ie_{i_1}\cdots e_{i_r}\right)=u_0+\cdots+u_r.
\end{equation}
Note that $u_{k}$ is a linear combination of monomials of length $k+(r-k)r\geq r$ and since $r\geq 2$ the monomials in $u_0,\dots, u_r$ have pairwise distinct lengths. Hence we conclude from (\ref{v_neigenvectori4}) that $u_r=-\alpha_n v_n$ and $u_0=\cdots = u_{r-1}=0$.
Now note that 
\begin{align*}
    f\left(\sum_i\lambda_ie_{i_r}\cdots e_{i_1}\right)&=\sum_i\lambda_if(e_{i_r})\cdots f(e_{i_1})\\&=\sum_i\lambda_i(2\alpha_{i_r}e_{i_r}+v_{i_r})\cdots(2\alpha_{i_1}e_{i_1}+v_{i_1})\\&=(u_0+2u_1+\cdots +2^ru_r)=-2^r\alpha_nv_n.
\end{align*}
Therefore $v_n$ lies in the image of $f$ for all $n$. Hence Theorem \ref{good} implies that $f$ is surjective.
\end{proof}

There is another situation in which the homomorphism $f$ is surjective. Let $E^{(n)}$ be the subalgebra of $E$ generated by $e_1,\dots, e_n$. Then $E^{(0)}\subset E^{(1)}\subset \ldots \subset E^{(n)}\subset \ldots$. Moreover, $E=\cup_{n\geq 0}E^{(n)}$.

\begin{corollary}\label{chain condition}
If $f$ is a homomorphism and there exist $m_1<m_2<\cdots<m_i< \cdots$ such that $\varphi(E^{(m_i)})= E^{(m_i)}$ for all $i$ then $f$ is an automorphism of $E$.
\end{corollary}
\begin{proof}
Let $i\in \mathbb{N}$. Since $\varphi(E^{(m_i)})= E^{(m_i)}$ we conclude that $e_j,v_j\in E^{(m_i)}$ for all $j=1,\dots, m_i$. Then it is clear that $f(E^{(m_i)})\subset E^{(m_i)}$ and since $f$ is injective and $E^{(m_i)}$ is finite dimensional we conclude that $f(E^{(m_i)})= E^{(m_i)}$. Since this holds for all $i\in\mathbb{N}$ and $E=\cup_i E^{(m_i)}$ we conclude that $f$ is surjective. 
\end{proof}

For $I\subseteq \mathbb{N}$ let $E_I$ be the subalgebra of $E$ generated by $\{e_i\mid i\in I\}$.

\begin{corollary}\label{E_I}
Let $I=\{i\in \mathbb{N}\mid v_i=0\}$ and let $J=\mathbb{N}\setminus I$. If $v_j\in E_I$ for all $j\in J$ and $f$ is a homomorphism then $f$ is an automorphism of $E$.
\end{corollary}
\begin{proof}
Note that $f(e_i)=2\alpha_ie_i$ for all $i\in I$, hence the elements of $E_I$ are eigenvectors of $f$ with an eigenvalue different from $0$. Hence we conclude that $E_I\subseteq \mathrm{Im}\, f$, in particular $v_j\in \mathrm{Im}\, f$ for all $j$. Hence Theorem \ref{good} implies that $f$ is surjective.
\end{proof}

\begin{corollary}\label{type4}
If there exist $a<b$ such that $v_i\in e_ae_bE$ for all $i$ then $f$ is an isomorphism.
\end{corollary}
\begin{proof}
Note that $v_iv_j = 0$ for all $i,j$, hence $f$ is an injective homomorphism.
Let us show that $f$ is surjective. Given $w_i = e_ae_be_{i_1}\cdots e_{i_m}$, note that $$f(w_i) = f(e_ae_be_{i_1}\cdots e_{i_m}) = (2\alpha_ae_a + v_a)(2\alpha_be_b +v_b) \cdots (2\alpha_{i_m}e_{i_m} + v_{i_m}).$$ Expanding the right-hand side, we have $$f(w_i) = 2^{2+m}\alpha_a\alpha_b\alpha_{i_1}\cdots \alpha_{i_m} e_ae_be_{i_1}\cdots e_{i_m},$$ hence $w_i \in \mathrm{Im}\, f$. As $v_i$ is a linear combination of such monomials and $f$ is a homomorphism, we have that $v_i \in \mathrm{Im}\, f$ and by item $(ii)$ of Theorem \ref{good} $f$ is surjective.
\end{proof}

A concrete example of an automorphism satisfying the condition of Corollary~\ref{type4} can be found in \cite[Theorem 14]{anagomes}, and the above corollary provides an alternative proof of Theorem~15 therein.

An automorphism of a Grassmann algebra is said to be of \textit{canonical type} if $\varphi(e_{i})$ is a linear combination of monomials of odd length for all $i$. The following result provides a classification of the superalgebras of a finite-dimensional Grassmann algebra induced by automorphisms of canonical type.

\begin{corollary}\label{canon}
Let $\varphi$ be an automorphism of order two of a finite dimensional Grassmann algebra $E$. If $\varphi$ is of canonical type then $E_{\varphi}\simeq E_{\varphi_l}$.
\end{corollary}
\begin{proof}
Let $E$ be the finite dimensional Grassmann algebra generated by $n$ elements and $\varphi: E \rightarrow E$ be an automorphism of canonical type, that is, $v_i$  is a linear combination of monomials of odd length, for all $i=1,\ldots, n$. Hence we have $v_iv_j = - v_jv_i$ for all $i,j$ and, by item $(iii)$ of Theorem \ref{good}, $f$ is an injective homomorphism. As $E$ is finite dimensional, we conclude that $f$ is also surjective. Therefore, item $(iv)$ of Theorem \ref{good} implies that $E_{\varphi} \simeq E_{\varphi_l}$. 
\end{proof}


In the next results we characterize the automorphisms of $E$ of order two that fix the center and prove that the corresponding gradings are isomorphic to the canonical one. These automorphisms are closely related to the sequences in the next lemma.

\begin{lemma}
    Consider the sequence $X_1,X_2,\dots$ of elements of $E$ such that 
\begin{equation}\label{fund}
e_iX_j+e_jX_i=0.
\end{equation}
Then there exist $G_1,G_2,\dots$ in $E$ such that 
\begin{equation}\label{xi}
X_i=e_i(G_1+\cdots+e_1\cdots e_{k-1}G_k+\cdots+e_1\cdots e_{i-1}G_i)
\end{equation}
for all $i$. In particular, if $X_i\in Z(E)$ for all $i$, then $X_iX_j=0$ for all $i,j$.
\end{lemma}

\begin{proof}
    
Note that (\ref{fund}) for $i=j=1$ implies that $e_1X_1=0$, hence there exists $G_1\in E$ such that $X_1=e_1G_1$. Now assume that we have chosen $G_1,\dots, G_n$ such that (\ref{xi}) holds for $i=1,\dots, n$. Let 
\[
Y_i=e_i(G_1+\cdots+e_1\cdots e_{k-1}G_k+\cdots+e_1\cdots e_{n-1}G_n)
\]
for all $i$. Then $Z_i=X_i-Y_i$ is a solution for (\ref{fund}) such that 
$Z_1=\cdots = Z_n=0$. Hence it follows from (\ref{fund}) that $Z_i\in e_1\cdots e_nE$ for all $i$. In particular $Z_{n+1}\in e_1\cdots e_ne_{n+1}E$, hence there exists $G_{n+1}\in E$ such that 
$Z_{n+1}=e_{n+1}e_1\cdots e_{n-1}e_nG_{n+1}$. Therefore we obtain a $G_{n+1}\in E$ such that (\ref{xi}) holds also for $n+1$.

Now assume that $X_i\in Z(E)$ for all $i$. We may assume that $i\leq j$, then we have \[X_iX_j=-e_ie_j(G_1+\cdots+e_1\cdots e_{k-1}G_k+\cdots+e_1\cdots e_{i-1}G_i)^2=0.\]
\end{proof}

Next we establish a result that will be used in the proof of Proposition \ref{16}, the proof is the same as the one of \cite[Theorem 15]{agpkauto}, we present it here for the convenience of the reader.

\begin{proposition}\label{15}
There is no automorphism $\varphi$ of order $2$ such that $\varphi_l$ is the identity on $E$.
\end{proposition}
\begin{proof}
If $\varphi_l$ is the identity on $E$ then $\varphi_l(e_i) = e_i$ for each $i$. We write $\varphi(e_i) = e_i + v_i$ where $v_i$ is a linear combination of monomials of lengths $\ge 2$, and let $s$ be the least length of a monomial that appears with non-zero coefficient in some of the $\{v_i\mid i\in\mathbb{N}\}$. Take an index $j$ such that $\varphi(e_j) = e_j+ \beta e_{j_1} \cdots e_{j_s} + w$ where $\beta\ne 0$ is in $F$ and $w$ is a linear combination of monomials of lengths $\ge s$ different from $e_{j_1} \cdots e_{j_s}$. Then we have $\varphi^2(e_j)=e_j$ and this can be written as 
\begin{align*}
e_j&= \varphi^2(e_j) = \varphi(e_j+ \beta e_{j_1} \cdots e_{j_s} + w) \\
&=(e_j+ \beta e_{j_1} \cdots e_{j_s} + w) + \beta\varphi(e_{j_1})\cdots \varphi(e_{j_s}) + \varphi(w).
\end{align*}
Clearly $\varphi(e_{j_1})\cdots \varphi(e_{j_s}) = e_{j_1} \cdots e_{j_s} +$ some terms of lengths $\ge s$ all of them different from $e_{j_1} \cdots e_{j_s}$. 

Therefore we obtain $e_j = e_j + 2\beta e_{j_1} \cdots e_{j_s} +$ terms of lengths $\ge s$, all of them different from $e_{j_1} \cdots e_{j_s}$. Hence $\beta=0$, a contradiction.
\end{proof}

\begin{proposition}\label{16}
     Let $\varphi(e_i) = \alpha_i e_i + v_i$ be an automorphism of order $2$ of the Grassmann algebra, where $v_i \in Z(E)$. The following statements are equivalent:
     \begin{enumerate}
         \item [(i)] $E_{0,\varphi} = Z(E)$.
         \item [(ii)] $\varphi(x) = x$, for all $x\in Z(E)$.
         \item [(iii)] $E_{\varphi} \simeq E_{can}$.
     \end{enumerate}
\end{proposition}
\begin{proof}

Let $x\in Z(E)$. From $(i)$ it follows that $x\in E_{0,\varphi}$, hence $\varphi(x) = x$.
Now assuming that $(ii)$ holds, we have 
    \begin{align*}
        e_ie_j = \varphi(e_ie_j) &= (\alpha_i e_i + v_i)(\alpha_j e_j + v_j) \\
        &= \alpha_i \alpha_j e_i e_j + \alpha_i e_iv_j + \alpha_j v_i e_j + v_iv_j.
    \end{align*} 

    Hence, $\alpha_i \alpha_j = 1$ for all $i,j$. By Proposition \ref{15}, we have $\alpha_i = -1$ for all $i$. Then $-e_iv_j - v_ie_j + v_iv_j = 0$ and we have $e_iv_j + v_ie_j = 0$ and $v_iv_j = 0$. Hence these automophisms are in correspondence with the sequences that satisfy (\ref{fund}). 

    We now show that $E_{\varphi} \simeq E_{can}$. Initially notice that the condition $\alpha_i = -1$ for all $i$ implies that $\varphi_l(e_i) = -e_i$ for all $i$, hence $E_{\varphi_l} = E_{can}$. Then, let us prove that $E_{\varphi} \simeq E_{\varphi_l}$. Let  $f:E \rightarrow E$ be the linear transformation of Theorem \ref{good}. The condition $v_iv_j = 0$ implies that $f$ is an injective homomorphism. Moreover, 
    \begin{align*}
    f(e_ie_j) &= (-2e_i + v_i)(-2e_j + v_j) \\
    &= 2^2 e_ie_j -2e_iv_j -2v_ie_j + v_iv_j \\
    &= 2^2 e_ie_j
    \end{align*} so $e_ie_j \in \mathrm{Im}\, f$, hence $v_i \in \mathrm{Im}\, f$ for all $i$. By Theorem \ref{good} we have $E_{\varphi} \simeq E_{\varphi_l}$, hence $E_{\varphi} \simeq E_{can}$. The proof that $(iii)$ implies $(i)$ can be seen in \cite[Theorem 10]{anagomes}.
   
\end{proof}

An example of an automorphism that satisfies the above conditions can be found in \cite[Proposition 10]{agpkauto} for the case $k = 0$.

\subsection{The isomorphism problem and the canonical map}

We now derive results concerning the isomorphism problem for superalgebras, beginning with the following proposition. Let $\varphi\in Aut^{\ast}(E)$ be an automorphism (or involution) satisfying $\varphi^{2} = \textrm{Id}$.

\begin{proposition}\label{classified superalgebras general}
Assume that $\varphi$ satisfies the conditions of the Corollaries~\ref{vi in Er}, \ref{chain condition}, \ref{E_I}, or \ref{type4}. If $\varphi$ is an automorphism then $E_{\varphi}$ and $E_{\varphi_{l}}$ are isomorphic superalgebras. Moreover, if $\varphi$ is an involution, then $(E,\varphi) \simeq (E,\varphi_{l})$.
\end{proposition}

\begin{proof}
This is an immediate consequence of the above corollaries.   
\end{proof}

We remark that the last proposition provides a partial answer to Conjecture~\ref{conj 1}.

\begin{remark}\label{homeneous pi-equivalenc}
Let $\varphi$ and $\psi$ be automorphisms of $E$ such that $\varphi^{2} = \psi^{2} = \textrm{Id}$. We remark that $T_{2}(E_{\varphi_{l}}) = T_{2}(E_{\psi_{l}})$ if and only if $E_{\varphi_{l}}\simeq E_{\psi_{l}}$, see \cite[Proposition 3]{anagomes}.
\end{remark}

We are now in a position to state that, if $\varphi$ satisfies certain conditions, the superalgebra $E_{\varphi}$ is completely determined by its $\mathbb{Z}_2$-graded polynomial identities. This means that, under these conditions, the isomorphism problem has a positive answer.

\begin{corollary}
	Let $\varphi$ and $\psi$ be automorphims of the Grassmann algebra $E$ satisfying the conditions of the Corollaries~\ref{vi in Er}, \ref{chain condition}, \ref{E_I}, or \ref{type4}, and let $E_{\varphi}$  and $E_{\psi}$ be the induced superalgebras. Then  $T_{2}(E_{\varphi}) = T_{2}(E_{\psi})$ if and only if $E_{\varphi}$ and $E_{\psi}$ are isomorphic superalgebras. 
\end{corollary}
\begin{proof}
	By Proposition \ref{classified superalgebras general}, we have $E_{\varphi}\simeq E_{\varphi_{l}}$ and $E_{\psi}\simeq E_{\psi_{l}}$. Therefore, $T_{2}(E_{\varphi_{l}}) = T_{2}(E_{\varphi})=T_{2}(E_{\psi})=T_{2}(E_{\psi_{l}})$. From Remark \ref{homeneous pi-equivalenc}, it follows that $E_{\varphi_{l}}\simeq E_{\psi_{l}}$ and we obtain
	\[E_{\varphi}\simeq E_{\varphi_{l}}\simeq E_{\psi_{l}}\simeq E_{\psi},\]
	and the result follows.
\end{proof}

In the next section, we will see that, if $\varphi$ is an involution, the $T_{\ast}$-ideal $T_{\ast}((E,\varphi))$ is not enough to recover the algebra with involution $(E,\varphi)$. Furthermore, we will prove that the Remark \ref{homeneous pi-equivalenc} holds true only in the context of a countable-dimensional Grassmann algebras.

The results presented here provide supporting evidence for Conjecture~\ref{conj 1}. We believe that a general proof of this conjecture is far from trivial. A more natural approach is to investigate the following related conjecture.

\begin{conjectura}\label{conj 2}
Every superalgebra structure on the Grassmann algebra $E$ is PI-equivalent to some homogeneous superalgebra on $E$.
\end{conjectura}

The conjecture has a positive answer for automorphisms of canonical type under certain technical conditions; see \cite{anisimov 2}.

\section{The isomorphism problem for involution algebras}\label{section homogeneous case}

    From now on, our goal is to study homogeneous involutions in greater detail. The main purpose of this section is to prove that, in terms of $\ast$-isomorphism, the parameters $c_{+}(\circ)$ and $c_{-}(\circ)$ (defined in Section~\ref{simplification}) characterize the algebra with involution $(E, \circ)$. In the context of homogeneous superalgebras, we show that Remark~\ref{homeneous pi-equivalenc} holds if and only if $L$ has a countable basis, either finite or infinite.

We have the following observation on automorphisms of $E$ that is useful.

\begin{lemma}\label{decompaut}
Let $g$ be an automorphism of $E$. Then for every $e\in L$ there exist unique $b\in L$ and $w\in (E^{\prime})^2$ such that $g(e)=b+w$. Moreover $b=0$ if and only if $e=0$.
\end{lemma}
\begin{proof}
Note that $x\in E^{\prime}$ if and only if $x^n=0$ for sufficiently large $n$. Hence $E^{\prime}$ is invariant by any automorphism of $E$. Note that $(E^{\prime})^2$ is also invariant by any automorphism of $E$. In particular $g(e)\in E^{\prime}$ and we have the desired decomposition. It is clear that $b=0$ if $e=0$. Now assume that $b=0$, hence $g(e)=w\in (E^{\prime})^2$. However $(E^{\prime})^2$ is invariant by $g^{-1}$, hence we conclude that $e=g^{-1}(w)\in (E^{\prime})^2$, since $e\in L$ we conclude that $e=0$. 
\end{proof}

As an application of Lemma \ref{decompaut}, we have the following theorem.

\begin{theorem}\label{main theorem}
Let $\circ_1$ and $\circ_2$ be homogeneous involutions on $E$. Then $(E,\circ_1)$ is $\ast$-isomorphic to $(E,\circ_2)$ if and only if $c_+(\circ_1)=c_+(\circ_2)$ and $c_-(\circ_1)=c_-(\circ_2)$.
\end{theorem}

\begin{proof}
Assume that $(E,\circ_1)\simeq (E,\circ_2)$ and let $g:(E,\circ_1)\rightarrow (E,\circ_2)$ be a $\ast$-isomorphism. Let $\{e_1,e_2,\dots\}$ be a basis of $L$ such that $e_i^{\circ_1}=\alpha_i e_i$, where $\alpha_{i}=\pm 1$. Lemma \ref{decompaut} implies that $g(e_i)=b_i+w_i$ where $b_i\in L$ and $w_i\in (E^{\prime})^2$. Note that $g(e_i)^{\circ_2}=\alpha_ig(e_i)$ and since every monomial in $E$ is either symmetric or skew-symmetric we conclude that $b_i^{\circ_2}=\alpha_i b_i$. Now we claim that $\{b_1,b_2,\dots\}$ is a linearly independent set. Indeed, given a natural number $n$, let $\lambda_1,\dots, \lambda_n$ be scalars such that \[\lambda_1b_1+\cdots+\lambda_nb_n=0.\] Then we have \[g(\lambda_1e_1+\cdots+\lambda_ne_n)=\lambda_1b_1+\cdots+\lambda_nb_n+\lambda_1w_1+\cdots+\lambda_nw_n=\lambda_1w_1+\cdots+\lambda_nw_n\in (E^{\prime})^2.\] Thus for $e=\lambda_1e_1+\cdots+\lambda_ne_n$ we conclude that $g(e)\in (E^{\prime})^2$. Lemma \ref{decompaut} implies that $e=0$. Then we conclude that $\lambda_1=\cdots=\lambda_n=0$. This proves the claim that $\{b_1,b_2,\dots\}$ is a linearly independent set.
Then we conclude that 
\begin{align*}
c_+(\circ_2)=\mathrm{dim}\,L^{\circ_2,+}\geq \#\{i\mid b_i^{\circ_2}=b_i\}=\#\{i\mid \alpha_i=1\}=c_+(\circ_1).
\end{align*}
Hence $c_+(\circ_2)\geq c_+(\circ_1)$. It is clear that a modification of this argument proves that $c_+(\circ_1)\geq c_+(\circ_2)$. Then we conclude that $c_+(\circ_1)=c_+(\circ_2)$. The proof that $c_-(\circ_1)= c_-(\circ_2)$ is analogous.

The converse statement is obvious.
\end{proof}

    We now present a consequence of the theorem above. 
In general, given an involution $\circ$ of $E$, the following result shows that $(E, \circ)$ is not completely determined by its $\ast$-identities. 
This implies that the isomorphism problem does not have a positive answer in this setting.

\begin{corollary}
Over an infinite field of characteristic different from two, there exist involutions $\circ_1$ and $\circ_2$ on $E$ such that the structures $(E, \circ_1)$ and $(E, \circ_2)$ are PI-equivalent but not $\ast$-isomorphic.
\end{corollary}

	\begin{proof}
		Let $\circ_1$ and $\circ_2$ be homogeneous involutions of $E$ such that $c_{+}(\circ_{1})=0$ and $c_{+}(\circ_{2})=1$. According to the paper \cite{centdimasdalton}, the structures $(E, \circ_{1})$ and $(E, \circ_{2})$ are PI-equivalent. On the other hand, by Theorem \ref{main theorem}, it follows that  $(E, \circ_{1})$ and $(E, \circ_{2})$ are not $\ast$-isomorphic. 
	\end{proof}

 The previous result differs significantly from what happens in the case of homogeneous superalgebras. We will see that the identities of a $\mathbb{Z}_{2}$-grading on $E$ completely characterize the structure, when $L$ has a countable basis (finite or infinite). Moreover, the last condition is necessary and sufficient for the first.
 

\begin{proposition}
Let $E$ be the Grassmann algebra of a vector space $L$ of dimension $n>1$ over a field $F$ of characteristic different from $2$. Let $E_h$ be a homogeneous $\mathbb{Z}_2$-grading on $E$. The polynomial \[p_{n,k}(y_1,\dots, y_k,z_{k+1},\dots, z_n)=y_1 \dots y_k z_{k+1} \dots z_n\] is not an identity for $E_h$ if and only if $c_{+}(E_h)=k$.
\end{proposition}
\begin{proof} We first assume that $p_{n,k}$ is not an identity for $E_h$. We fix a basis $B$ for $L$ of homogeneous elements and a corresponding basis $D$ for $E$. There exists a substitution of the indeterminates by monomials in $D$ that does not result in zero. Note that each indeterminate is replaced by a monomial with length $>0$, thus if one of these monomials has length greater than one then the number of generators in $B$ involved is greater than $n$. Since $\#B=n$, the product of the monomials is zero and the result of the substitution is also zero. This is a contradiction, hence in a substitution that does not result in zero the indeterminates are replaced by elements of $B$. It is clear that these elements are pairwise distinct. As a consequence we conclude that $c_{+}(E_h)\geq k$ and $c_{-}(E_k)\geq n-k$. Since $c_{+}(E_h)+c_{-}(E_h)=n$ we conclude that $c_{+}(E_h)= k$. The converse is clear, indeed if $c_{+}(E_h)= k$ there exists a basis $B=\{e_1,\dots, e_n\}$ of $L$ such that $e_1,\dots, e_k$ have degree $0$ and $e_{k+1},\dots, e_n$ have degree $1$. We replace $y_i$ with $e_i$, for $i=1,\dots, k$ and $z_j$ with $e_j$ for $j=k+1,\dots, n$ to conclude that \[p_{n,k}(e_1,\dots, e_k,e_{k+1},\dots, e_n)=e_1\cdots e_n\neq 0.\]
\end{proof}

Note that in the result above if $n=1$ we have two homogeneous gradings: the trivial one in which $z_{1}$ is an identity and one in which $z_1$ is not an identity, hence in this case we can distinguish the gradings by means of their polynomial identities.

 \begin{theorem}\label{isom}
Let $E$ be the Grassmann algebra of a vector space $L$ of arbitrary dimension. The homogeneous $\mathbb{Z}_2$-gradings $E_{\varphi_1}$ and $E_{\varphi_2}$ are isomorphic if and only if $c_{+}(\varphi_1)=c_{+}(\varphi_2)$ and $c_{-}(\varphi_1)=c_{-}(\varphi_2)$.
\end{theorem}
\begin{proof}
It is enough to apply the same idea of the proof of Theorem \ref{main theorem}.
\end{proof}

\begin{theorem}
Let $E$ be the Grassmann algebra of an infinite dimensional vector space $L$. Then the homogeneous $\mathbb{Z}_2$-gradings on $E$ are determined up to isomorphism by its graded polynomial identities if and only if the dimension of $L$ is countable.
\end{theorem}
\begin{proof}
Let $\{e_i\mid i\in I\}$ be a basis for $L$. We denote by $\# S$,  the cardinality of the set $S$. Assume that $\#I>\#\mathbb{N}$. We have $\#(I\times \{1,2\}) = \#I$ and $\#(I\dot\cup\mathbb{N})=\#I$ (see \cite{J}). The equality $\#(I\times\{1,2\})=\#I$ implies that there exist $J_1,J_2\subset I$ such that $\#J_1=\#J_2=\#I$, $J_1\cap J_2=\emptyset$ and $J_1\cup J_2=I$. The equality $\#(I\dot\cup\mathbb{N})=\#I$ implies that there exist $K_1,K_2\subset I$ such that $\#K_1=\#I$, $\#K_2=\#\mathbb{N}$, $K_1\cap K_2=\emptyset$ and $K_1\cup K_2=I$. We construct gradings $E_1$ and $E_{2}$ on $E$ in the following way: $E_1$ (resp $E_2$) is the homogeneous grading on $E$ where $e_i$ has degree $0$ if $i\in J_1$ (resp. $i\in K_1$) and $e_i$ has degree $1$ if $i\in J_2$ (resp. $i\in K_2$).

Then $c_{+}(E_1)=c_{-}(E_1)=\#I$ and $c_{+}(E_2)=\#I$, $c_{-}(E_2)=\#\mathbb{N}<\#I$. Theorem \ref{isom} implies that the gradings $E_1$ and $E_2$ are not isomorphic. However it is clear that $Id(E_1)=Id(E_{\infty})=Id(E_2)$. Hence if the $\mathbb{Z}_2$-gradings on $E$ are determined up to isomorphism by its graded polynomial identities then the dimension of $L$ is countable. The converse is a known result.
\end{proof}

\section{Concrete involutions of $E$}\label{section examples}

Providing examples of homogeneous involutions of $E$
is straightforward. However, examples of non-homogeneous involutions are less frequently encountered. Below, we present such examples.

\begin{example}\label{ex 1-inv-non}
	First of all, we fix an infinite set $I\subset\mathbb{N}$, with $I\neq\mathbb{N}$. Let $I^{+}$ and $I^{-}$ be subsets of $I$ so that $I=I^{+}\cup I^{-}$ is a disjoint union and $J=\mathbb{N}\setminus I$.
	
	For each $j\in J$, we construct $d_{j}\in E$ by the following rules:
	
	\begin{enumerate}
		\item [(1)] $d_{j}=\lambda_{j,1}w_{j,1}+\cdots +\lambda_{j,n_j}w_{j,n_j}$, with $\lambda_{j,1},\ldots, \lambda_{j,n_j}$ are non-zero scalars and  each $w_{j,k}\in D$ has length $2q_{j,k}+1$, where $q_{j,k}$ is even.

		\item [(2)] Each $w_{j,k}$ is product of generators in $\{e_{i}\mid i\in I\}$, and has an even number of generators in $\{e_{i}\mid i\in I^{-}\}$.
		
	\end{enumerate}

	Now, let $\varphi^{\prime\prime}: \Omega\to E$ be the map given by
	
	\[
	\varphi^{\prime\prime}(e_{i}) =\begin{cases} e_{i},\text{ if }  i\in I^{+}\\ -e_{i}, \text{ if } i\in I^{-} \\
		-e_{i}+d_{i}, \text{ if } i\in J
	\end{cases}.
	\]
	
	We define $\varphi^{\prime}: D\to E$ by
	\[\varphi^{\prime}(e_{i_1}\ldots e_{i_t})=\varphi^{\prime\prime}(e_{i_t})\ldots\varphi^{\prime\prime}(e_{i_1}).\]
	
	Due to rule (1), we can extend  $\varphi^{\prime}$ to a linear transformation $\varphi: E\to E$ satisfying $\varphi(xy)=\varphi(y)\varphi(x)$, for all $x, y\in E$. In order to show that $\varphi$ is an involution, it remains to prove $\varphi^{2}=\mathrm{Id}$.
	
	For $j\in J$, let $w_{j,k}=(e_{i_1}\ldots e_{i_q})e_{i_{q
			+1}}(e_{i_{q+2}}\ldots e_{i_{2q+1}})$, com $i_{1}<\cdots < i_{q} < i_{q+1} < i_{q+2}<\cdots <i_{2q+1}$, and $q=q_{j,k}$ is even. According to rule $(2)$, there exists an even number of  skew-symmetrics
            generators in $w_{j,k}$. So,
	\[\varphi(w_{j,k}) = (e_{i_{2q+1}}\ldots e_{i_{q+2}})e_{i_{q
			+1}}(e_{i_q}\ldots e_{i_1} ).\]
	
	As both $e_{i_1}\ldots e_{i_q}$ and $e_{i_{q+2}}\ldots e_{i_{2q+1}}$ belong to $Z(E)$, one has
	\[\varphi(w_{j,k}) =(e_{i_q}\ldots e_{i_1} )e_{i_{q
			+1}} (e_{i_{2q+1}}\ldots e_{i_{q+2}}).\]
	On the other hand, since $e_{i_q}\ldots e_{i_1}$ and $e_{i_{2q+1}}\ldots e_{i_{q+2}}$ have the same length and its indices are ordered  from highest to lowest, we obtain $e_{i_q}\ldots e_{i_1} = \alpha e_{i_1}\ldots e_{i_q}$ and $ e_{i_{2q+1}}\ldots e_{i_{q+2}}=\alpha e_{i_{q+2}}\ldots e_{i_{2q+1}}$, where $\alpha = \pm 1$. Therefore $\varphi(w_{j,k}) = w_{j,k}$ and $\varphi(d_j) = d_{j}$. 
	
	We are in position to show that $\varphi^{2}= \mathrm{Id}$. For $i\in I$, it is clear that $\varphi^{2}(e_{i})=e_{i}$. For $j\in J$, we have 
	\[\varphi^{2}(e_{j}) = \varphi(-e_{j} + d_{j})= -\varphi(e_{j}) + d_{j}=-(-e_{j} + d_{j}) + d_{j}=e_{j}.\]
	
	We conclude that $\varphi$ is an involution of $E$. Besides, if $J$ is infinite, there are infinite generators of $L$ which are not in $E^{(\varphi, +)}\cup E^{(\varphi, -)}$.
\end{example}

\begin{example}\label{ex 2-inv-non}
	Similar to Example \ref{ex 1-inv-non}, we consider the sets $I$, $I^{+}$, $I^{-}$ e $J$. Here, we assume $I^{-}\neq\emptyset$. For each $j\in J$, we define $f_{j}\in E$ by the rules:
	
	\begin{enumerate}
		
		\item [(1)] $f_{j}=\lambda_{j,1}w_{j,1}+\cdots +\lambda_{j,n_j}w_{j,n_j}$, with $\lambda_{j,1},\ldots, \lambda_{j,n_j}$ are non-zero scalars and  each $w_{j,k}\in D$ has length $2q_{j,k}+1$, where $q_{j,k}$ is odd.
			
		\item [(2)] Each $w_{j,k}$ is product of generators in $\{e_{i}\mid i\in I\}$, and has an odd number of generators in $\{e_{i}\mid i\in I^{-}\}$.

	\end{enumerate}
	
	We define the map $\psi^{\prime\prime}: \Omega\to E$ given by
	
	\[
	\psi^{\prime\prime}(e_{i}) =\begin{cases} e_{i},\text{ if }  i\in I^{+}\\ -e_{i}, \text{ if } i\in I^{-} \\
		-e_{i}+f_{i}, \text{ if } i\in J
	\end{cases}.
	\]
	
	Let $\psi^{\prime}: D\to E$ given by
	\[\psi^{\prime}(e_{i_1}\ldots e_{i_t})=\psi^{\prime\prime}(e_{i_t})\ldots\psi^{\prime\prime}(e_{i_1}).\]
	
	We can extend $\psi^{\prime}$ to a linear transformation $\psi: E\to E$. It is possible to prove that $\psi$ is an involution of $E$.
	
\end{example}

\begin{example}\label{ex 3-inv-non}
	Let $k$ be an even number, $I^{+}=\{1,\ldots, k\}$, $I^{-}=\{k+1,\ldots, 2k+3\}$, $I=I^{+}\cup I^{-}$, and $J=\mathbb{N}\setminus I$. We define the map $\sigma^{\prime\prime}: \Omega\to E$ by
	
		\[
	\sigma^{\prime\prime}(e_{n}) =\begin{cases} e_{n},\text{ if }  n\in I^{+}\\ -e_{n}, \text{ if } n\in I^{-} \\
		-e_{n}+\lambda e_{1}\ldots e_{k}e_{k+1}\ldots e_{2k+3}e_{n}, \text{ if } n\in J
	\end{cases},
	\]
	where $\lambda\in F$. Let $\sigma^{\prime}: D\to E$ given by
	\[\sigma^{\prime}(e_{i_1}\ldots e_{i_t})=\sigma^{\prime\prime}(e_{i_t})\ldots\sigma^{\prime\prime}(e_{i_1}).\]
	
	For all $i$, $j$ it is easy to see that $\sigma^{\prime\prime}(e_{i})\sigma^{\prime\prime}(e_{j})+ \sigma^{\prime\prime}(e_{j})\sigma^{\prime\prime}(e_{i})=0$. Hence, we can extend $\sigma^{\prime}$ to a linear transformation $\sigma: E\to E$ satisfying $\sigma(xy)=\sigma(y)\sigma(x)$, for all $x, y\in E$. Moreover, if $n\in I$, we obtain $\sigma^{2}(e_{n})=e_{n}$. For $n\in J$, notice that
	
	\begin{align*}
		\sigma^{2}(e_{n})&=\sigma(-e_{n}+\lambda e_{1}\ldots e_{k}e_{k+1}\ldots e_{2k+3}e_{n})\\
		&=-(-e_{n}+\lambda e_{1}\ldots e_{k}e_{k+1}\ldots e_{2k+3}e_{n})\\
		&+ \lambda (-e_{n}+\lambda e_{1}\ldots e_{k}e_{k+1}\ldots e_{2k+3}e_{n})(-1)^{k+3}(e_{2k+3}\ldots e_{k+1})(e_{k}\ldots e_{1})\\
		&=e_{n}-\lambda e_{1}\ldots e_{k}e_{k+1}\ldots e_{2k+3}e_{n}+\lambda e_{n}(e_{2k+3}\ldots e_{k+1})(e_{k}\ldots e_{1})\\
		&=e_{n}-\lambda e_{1}\ldots e_{k}e_{k+1}\ldots e_{2k+3}e_{n}-\lambda (e_{k}\ldots e_{1})(e_{2k+3}\ldots e_{k+1})e_{n}\\
		&=e_{n}-\lambda e_{1}\ldots e_{k}e_{k+1}\ldots e_{2k+3}e_{n}-\lambda (e_{k}\ldots e_{1})(e_{2k+3}\ldots e_{k+4})(e_{k+3}e_{k+2}e_{k+1})e_{n}.
	\end{align*}
	
	As $e_{k}\ldots e_{1}=\alpha e_{1}\ldots e_{k}$, $e_{2k+3}\ldots e_{k+4}=\alpha e_{k+4}\ldots e_{2k+k}$, for $\alpha = \pm 1$, and $e_{k+3}e_{k+2}e_{k+1}=-e_{k+1}e_{k+2}e_{k+3}$, it follows that
	\[(e_{k}\ldots e_{1})(e_{2k+3}\ldots e_{k+4})(e_{k+3}e_{k+2}e_{k+1})e_{n}=-e_{1}\ldots e_{k}e_{k+1}\ldots e_{2k+3}e_{n}.\]
	Therefore, $\sigma^{2}(e_{n})=e_{n}$. So $\sigma$ is an involution of $E$. Moreover, only $2k+3$ generators are in $E^{(\varphi, +)}\cup E^{(\varphi, -)}$.
	
\end{example}

We finish this paper with the following remark.

\begin{remark}
	Let $\varphi$, $\psi$ and $\sigma$ be the involutions of Examples \ref{ex 1-inv-non}, \ref{ex 2-inv-non} and \ref{ex 3-inv-non}. Then $(E,\varphi)\simeq (E,\varphi_{l})$, $(E,\psi)\simeq (E,\psi_{l})$ and $(E,\sigma)\simeq (E,\sigma_{l})$. Indeed, the involutions $\varphi$ and $\psi$ satisfy the conditions of Corollary \ref{E_I}, so we obtain $(E,\varphi)\simeq (E,\varphi_{l})$, $(E,\psi)\simeq (E,\psi_{l})$. Besides, it is easy to see that the canonical map $f$ of Theorem \ref{good} is an $\ast$-isomorphism from $(E,\sigma_{l})$ to $(E,\sigma)$.

\end{remark}

\noindent\textbf{ACKNOWLEDGMENTS}

D. Diniz was partially supported by Conselho Nacional de Desenvolvimento Cient\'ifico e Tecnol\'ogico (CNPq) grant No.~304328/2022-7. 

This study was financed in part by the Coordena\c{c}\~ao de Aperfei\c{c}oamento de Pessoal de N\'{i}vel Superior - Brasil (CAPES) - Finance Code 001.

\vspace{0,5cm}

\noindent\textbf{DATA AVAILABILITY:}

This study did not use or generate any datasets.

\vspace{0,5cm}

\noindent\textbf{COMPETING INTERESTS:}

The authors have no competing interests to report.

\end{document}